\documentclass[reqno,11pt]{amsart}
\usepackage{amsfonts,amsmath,amssymb,amsthm}
\usepackage[margin=2.75cm,heightrounded]{geometry}
\usepackage{nccmath}
\usepackage{cite}
\usepackage[dvipsnames]{xcolor}
\usepackage[colorlinks=true]{hyperref}
\hypersetup{
  citecolor=red,
  linkcolor=blue,
  pdftitle={Stable solutions of the Ginzburg-Landau equation},
  pdfauthor={Yong Liu, Leiga Zhao}
}
\newtheorem{theorem}{Theorem}[section]
\newtheorem{lemma}[theorem]{Lemma}
\newtheorem{proposition}[theorem]{Proposition}

\theoremstyle{definition}

\theoremstyle{remark}

\numberwithin{equation}{section}
\allowdisplaybreaks

\newcommand{\R}{\mathbb{R}}
\newcommand{\C}{\mathbb{C}}
\newcommand{\Id}{\mathrm{Id}}
\newcommand{\cQ}{\mathcal{Q}}
\newcommand{\cS}{\mathcal{S}}
\newcommand{\qa}{\mathfrak{a}}
\newcommand{\qb}{\mathfrak{b}}
\newcommand{\qc}{\mathfrak{c}}
\newcommand{\qe}{\mathfrak{d}}
\DeclareMathOperator{\Div}{div}
\DeclareMathOperator{\tf}{tf}

\makeatletter
\renewcommand{\maketag@@@}[1]{\hbox{\m@th\normalsize\normalfont#1}}
\makeatother

\author{Yong Liu}
\address[Yong Liu]{School of Mathematics and Statistics,
  Beijing Technology and Business University, Beijing, China}
\email{yliumath@btbu.edu.cn}

\author{Leiga Zhao}
\address[Leiga Zhao]{School of Mathematics and Statistics,
  Beijing Technology and Business University, Beijing, China}
\email{zhaolg@btbu.edu.cn}
 
\begin{document}

\title
  {Stable solutions of the Ginzburg-Landau equation}
\begin{abstract}
We study stable solutions of the Ginzburg-Landau equation on $\R^2$
whose modulus tends to one at infinity. We prove that every such solution is either
a constant or, up to translation and multiplication by
a constant of modulus one, the standard vortex of degree $1$ or $-1$. The proof is based on writing the solution  as \(U\circ w\), where \(U\) is the standard vortex of degree one. By testing the stability inequality with suitable cutoffs of the two translation modes of \(U\) composed with \(w\), we derive a weighted estimate which forces \(w\) to be a Euclidean isometry.
\end{abstract}

\maketitle

\section{Introduction} 

In this paper, we are interested in the entire solutions of the Ginzburg--Landau
equation satisfying
\begin{equation}\label{GL}
 -\Delta u=u(1-|u|^2)\quad\text{in }\R^2,
 \qquad \lim_{|x|\to\infty}|u(x)|=1 .
\end{equation} Here $u$ is complex-valued function.  We may regard $\C$ as $\R^2$ with scalar
product $v\cdot w=\operatorname{Re}(v\bar w)$. On a bounded domain
$\Omega$ the energy is
\[
 E(u;\Omega)=\int_\Omega
 \left(\frac12|Du|^2+\frac14(1-|u|^2)^2\right)\,dx .
\]We call $u$ stable if
\[
 Q_u(\xi)=\int_{\R^2}\left(|D\xi|^2-(1-|u|^2)|\xi|^2
                   +2(u\cdot\xi)^2\right)\,dx\ge0
\]

Let $B_R:=\{x\in \R^2| |x|\leq R \}$. The condition in \eqref{GL} allows us to define the integer
$d=\deg(u/|u|,\partial B_R)$ for all sufficiently large $R$. This integer is called degree of the solution.  The work of Brezis--Merle--Rivière \cite{BMR} proved that finiteness of $\int_{\R^2}(1-|u|^2)^2\,dx$ implies the
condition at infinity in \eqref{GL} and the quantization identity for the potential energy
\[
 \int_{\R^2}(1-|u|^2)^2\,dx=2\pi d^2 .
\]
Note that  $|u|$ tends to 1 at infinity will imply finite potential energy. Indeed, this is Problem 2.5 in the list of Brezis
\cite{Brezis}, which has been proved in Chen--Wei--Yan--Yang \cite{CWYY} and
Lin--Yang--Yang--Yuan--Zhang \cite{LY}.  In particular, every solution of degree zero is
constant by \cite[Remark~1.2]{BMR}. It is also worth pointing out that when $d\ne0$ the Dirichlet
energy is infinite, this can been from the identity $|d\nabla\theta|=|d|/r$.

For $d\ne0$, a more precise description at infinity is obtained in
\cite{Shafrir}, \cite{M96}. It states that, if \[ u(re^{i\theta})=\rho(re^{i\theta})  e^{i(d\theta+\psi(re^{i\theta}))},
\] then
\[
 1-\rho(x)=\frac{d^2}{2|x|^2}+o(|x|^{-2}),\qquad
 \lim_{|x|\to\infty}\psi(x)=\psi_\infty\in\R .
\]
They describe the leading behavior of a solution in terms of its
degree. To understand what this integer tells us about the solution
in the interior, let us first recall the radial examples.

For $d\ge1$ the standard vortex of degree $d$ is
$U_d(re^{i\theta})=f_d(r)e^{id\theta}$, with $U_d(0)=0$.
Its radial factor is the positive solution of
\[
 f_d''+\frac{f_d'}r-\frac{d^2}{r^2}f_d+(1-f_d^2)f_d=0,\qquad
 f_d(0)=0,\qquad \lim_{r\to\infty} f_d(r)=1.
\]
For $d<0$ we set $U_d=\overline{U_{-d}}$. For existence, uniqueness
and monotonicity of the positive radial factor, we refer to
Hervé--Hervé \cite{HH} and Pacard--Rivière \cite{PR}.
Chen--Elliott--Tang \cite{CET}  studied  the choice  of the  initial
coefficient  at  the  origin by  a  shooting  method.  We shall use the
notation $U=U_1$ and $f=f_1$. In particular,  we have 
\begin{equation}\label{ode}
 f''+\frac{f'}r-\frac f{r^2}+(1-f^2)f=0,\qquad
 f(0)=0,\qquad f(+\infty)=1 .
\end{equation}

Brezis--Merle--Rivière \cite[Problem~4]{BMR} has proposed  the following question: whether
every nonconstant local minimizer on the plane agrees with $U$ up to
translation, a constant phase and complex conjugation.  Here a local
minimizer minimizes the energy on each bounded domain with its own
boundary values. Sandier
\cite{SandMin} proved that every such minimizer has finite potential
energy. Subsequently, Mironescu \cite{M96} proved that
every solution with finite potential energy and $|d|=1$ agrees with
$U_d$ up to translation  and a constant phase,  and classified the
 nonconstant local minimizers  in the same way.   Let us also mention that 
Gravejat--Pacherie--Smets \cite{GPS} defined a renormalized energy
by subtracting the energy of $U$ on expanding disks. They proved
uniqueness of its minimizer modulo translations and phase shifts
in their energy space, together with a coercivity estimate near the
orbit of $U$.

At $U_d$ the angular dependence is explicit, and the quadratic form
can be studied one Fourier frequency at a time. Ovchinnikov--Sigal
\cite{OS1} proved stability for $|d|=1$ and instability for
$|d|\ge2$. At degree one the symmetries lead to the three solutions
\[
 iU,\quad \partial_1U,\quad \partial_2U
 \quad\text{of}\quad
 \mathcal L_U\xi=-\Delta\xi-(1-|U|^2)\xi+2(U\cdot\xi)U=0 .
\]
They span the bounded kernel of $\mathcal L_U$
\cite{PR}. Del Pino--Felmer--Kowalczyk \cite{DFK}
related minimality and nondegeneracy to an inequality of Hardy
type. Del Pino--Juneman--Musso \cite{DJM} studied the corresponding
inhomogeneous equation, including the growth of solutions when
orthogonality conditions are relaxed.

On the disk with boundary condition $e^{i\theta}$,
Lieb--Loss \cite{LL} and Mironescu \cite{M95} have studied the second
variation at the radial solution and showed their strict local
minimality. Recently, for arbitrary disk radius, Chen--Liu--Wei--Yang
\cite{CLWY} proved global minimality and uniqueness, 
their proof uses in an essential way the degree one vortex on the whole plane. Note that 
 Ignat--Nguyen \cite{INlocal,INglobal} obtained local
and global minimality results for the corresponding problem on
the unit ball in dimension $n\ge2$, with values in $\R^n$ and
the identity as boundary datum.  

We recall that by definition, the Morse index is the maximal dimension of a real subspace on
which $Q_u$ is negative definite. Del Pino--Liu--Musso--Wei--Yang
\cite{DLMWY} computed this index for $U_2$ and $U_3$ and proved
their nondegeneracy. In the proof, they used explicit bounds for $f_2$ and $f_3$
to study the operators obtained by separation of variables. 

We know that the degree of a solution is intimately related to its zeros. In Brezis \cite[Open Problem~4]{BrSym}, it is  asked, whether a solution of
\eqref{GL} can have more than one zero. Brezis--Merle--Rivière
\cite[Problem~5]{BMR} had asked the same question under the
assumption of finite potential energy. Suppose for a moment that the
zeros are isolated (which seems to be the most natural assumption). Then there are finitely
many, say $a_1,\ldots,a_k$. For disjoint small disks around these
points, additivity of degree gives
\[
 d=\sum_{j=1}^k d_j,\qquad
 d_j=\deg\left(\frac{u}{|u|},\partial B_\delta(a_j)\right).
\] 
Mironescu \cite{M96} proved radial symmetry for nonzero
degree when a zero has order at least $|d|$. However, several simple zeros
can account for that same degree without satisfying this hypothesis, and there fore the classification in the presence of multiple zeros is not easy.

A related question is how to determine the positions of several
vortices. In a bounded domain with prescribed trace, the work of
Bethuel--Brezis--Hélein \cite{BBH} describes their interaction
through a renormalized energy as $\varepsilon\to0$ in
\[
 E_\varepsilon(v;\Omega)=\int_\Omega
 \left(\tfrac12|Dv|^2+\frac{(1-|v|^2)^2}{4\varepsilon^2}\right)\,dx .
\]
Lin \cite{Lin} used the heat flow to construct solutions near
nondegenerate local minima of the renormalized energy. We also point out that
Lin--Lin \cite{LinLin} treated nondegenerate critical points, including
saddle points. Del Pino--Kowalczyk--Musso \cite{DKM} developed a
variational reduction for vortices with local degrees $\pm1$ under
Dirichlet or Neumann conditions.  

There is a difficulty with applying the same description to
a fixed entire solution. On $B_1$ the map $u_R(y)=u(Ry)$ solves the
equation for $E_{1/R}$. Every fixed zero $a_j$ becomes $a_j/R$.
The estimates of Jerrard \cite{Jerrard} and Sandier \cite{Sand}
relate energy to degree, and the compactness theorem of
Jerrard--Soner \cite{JS} describes Jacobians under a logarithmic
energy bound. Finer estimates include the interaction energy
\cite{SS2}. Yet the signed point measures of the rescaled zeros in
the example above satisfy
\[
 \sum_{j=1}^k d_j\,\delta_{a_j/R}\ \rightharpoonup\ d\,\delta_0 .
\]
Thus even exact knowledge of this limit loses the individual
positions. In a different scaling, Sandier--Serfaty \cite{SS1}
used the stress tensor to obtain criticality conditions for limiting
vorticities. Under an energy convergence assumption, Rodiac
\cite{Rodiac} derived stability conditions by passing to the limit
in the second inner variation.

There have been some earlier works towards constructing nontrivial solutions on the whole plane. In this direction, Ovchinnikov--Sigal \cite{OS2,OS3} studied the energy
of widely separated vortices and proposed a construction of solutions
without radial symmetry. A correlation coefficient in the expansion
vanishes for the equilibria studied by Esposito \cite{Esp} and,
as Kurzke \cite{Kurzke} showed, for every vortex equilibrium. These works are related to the 
Brezis open problem 2.4 \cite[Open Problem~2.4]{Brezis}, which asks, whether every solution
of \eqref{GL} is radial up to the symmetries of the equation,
without any stability assumption. Chen--Liu--Wei--Yang
\cite[Theorem 1.1]{CLWY2} constructed a nonradial solution for
at least one $d\in\{8,9\}$. The main idea of that proof is to vary the angle of a cone and use
the change of Morse index of radial solutions in a degree argument. In particular, one can't expect radial symmetry for general solutions.  

In this paper, we aim to study the effect of stability on the classification of solutions. The main result is the following:
\begin{theorem}\label{main}
Suppose a solution $u$ of \eqref{GL} is stable. Then either $u$ is a constant, or for some
$\beta\in\R$ and $a_0\in\R^2$, it has the one of the forms
\[
 u(x)=e^{i\beta}U(x-a_0),\qquad
 u(x)=e^{i\beta}\overline{U(x-a_0)} .
\]
\end{theorem}

To close the introduction, we briefly sketch the main idea of the proof. The standard vortex solution $U$ maps the plane diffeomorphically onto the open unit
disk. Therefore, for every nonconstant solution we can  express $u$
as $U\circ w$. We evaluate the two translation fields of $U$ at
$w(x)$ and use them as variations after multiplication by a cutoff.
For an isometry $w$ these fields come from translations of the
solution itself. For a general $w$ the sum of the second variations controls
the change of lengths under $Dw$.

The main estimate bounds the limiting sum of these second variations
from above by a negative multiple of a weighted integral of
$|Dw\,Dw^t-\Id|^2$, see Proposition \ref{stronger}. To obtain the sign, we combine an identity for
the stress tensor with an integration by parts involving $D^2w$.
A choice of radial weights cancels the terms linear in
$Dw\,Dw^t-\Id$.  The remaining sign conditions depend only on $f$.
 We then verify them by interval arithmetic. By using stability, we conclude that  $w$ is a Euclidean isometry.

This paper is organized as follows. In Section~\ref{infty}, we deduce
the classification from a variational estimate and derive bounds on $w$
and its derivatives at infinity. The stress tensor identity in
Section~\ref{pull} and the weighted identity for $D^2w$ in
Section~\ref{hess} reduce the proof of this estimate to inequalities
for the radial factor $f$, which we verify in Section~\ref{verify}.

\section{A variational estimate and bounds at infinity}\label{infty}

In this section, we state the estimate for the two variations and deduce
Theorem~\ref{main} from it. We then estimate the derivatives of
$U^{-1}\circ u$.  

Throughout the proof $u$ is a nonconstant solution of \eqref{GL}.
Standard interior elliptic regularity \cite[Chapter~6]{GT} implies that $u$
is smooth. The strict bound $|u|<1$ is also a classical result
\cite[Appendix~A]{OS1}. We also need the stronger estimate of
Smyrnelis \cite[Theorem~3.3]{Smy},
\[
 |Du(x)|^2<1-|u(x)|^2\qquad(x\in\R^2).
\]
By Pacard--Rivière \cite{PR} and the expansion at zero
in \cite[Theorem~C]{M96}, $f'(r)>0$ for every $r\ge0$.
As $DU(0)=f'(0)\Id$ and the two eigenvalues of $DU$ for $r>0$
are $f'(r)$ and $f(r)/r$, the map $U$ is a smooth diffeomorphism
onto the open disk.

Let
\[
 w=U^{-1}\circ u,\qquad
 \xi_i(x)=(\partial_i U)(w(x)),\quad i=1,2 .
\]
Observe that these maps are smooth even at the zeros of $u$. We fix
$\chi\in C_c^\infty(B_2)$ with $0\le\chi\le1$ and $\chi=1$ on $B_1$,
and set $\chi_R(x)=\chi(x/R)$. For a real matrix $M$ we use
$|M|^2=\operatorname{tr}(MM^t)$.

\begin{proposition}\label{stronger}
For every nonconstant solution of \eqref{GL} the following limit
exists and satisfies
\begin{equation}\label{rig}
 \cQ:=\lim_{R\to\infty}\sum_{i=1}^2 Q_u(\chi_R\xi_i)
 \le -\frac1{1000}\int_{\R^2}
       \frac{|Dw\,Dw^t-\Id|^2}{(1+|w|^2)^3}\,dx .
\end{equation}
\end{proposition}
The proof of this proposition is the main task of this paper.

\begin{proof}[Proof of Theorem~\ref{main} from Proposition~\ref{stronger}]
A constant solution of \eqref{GL} has modulus one. Suppose now that
$u$ is nonconstant and stable. 

Observe that each term in the sum in \eqref{rig}
is nonnegative.
Thus $Dw\,Dw^t=\Id$ everywhere. Since $\det Dw$
has constant sign, there is a fixed $J\in O(2)$ such that
$J Dw\in SO(2)$ throughout the plane. The rigidity theorem of
Friesecke--James--Müller \cite[Theorem~3.1]{FJM} applied to $Jw$
on each disk $B_R$ implies that $Dw$ is constant there. Hence $w(x)=M(x-a_0)$ for some $M\in O(2)$ and $a_0\in\R^2$. This finishes the proof.
\end{proof}

To prove Proposition~\ref{stronger}, one of the steps is to integrate by parts on
expanding disks. For this purpose, we first estimate the derivatives of $w$. Here and below, constants in estimates at infinity
may depend on $u$. The proof of these estimates is more or less standard, we sketch the proof for completeness.
\begin{lemma}\label{far}
For a nonconstant solution of \eqref{GL}, $d\ne0$ and, as $R=|x|\to\infty$,
\[
 |w(x)|=\frac{R}{|d|}(1+o(1)),\qquad |Dw(x)|=O(1),\qquad
 |D^2 w(x)|=O(R^{-1}) .
\]
\end{lemma} 
\begin{proof}
By \cite{CWYY,LY}, $u$ has finite potential energy. Thus $d\ne0$
by \cite[Remark~1.2]{BMR}. By the expansion of Shafrir \cite{Shafrir},
recalled in \cite[Theorem~B]{M96},
\[
 z(x):=1-|u(x)|=\frac{d^2}{2R^2}+o(R^{-2}).
\]
Let $\varepsilon=4/R$ and set $v(y)=u(x+y/\varepsilon)$ for
$y\in B_2\subset\R^2$. Since $|x+y/\varepsilon|\ge R/2$, we have
\[
 -\Delta v=\varepsilon^{-2}(1-|v|^2)v,\qquad
 \|1-|v|^2\|_{L^\infty(B_2)}\le C\varepsilon^2 .
\]
Thus $v$ and $\Delta v$ are uniformly bounded on $B_2$, so the
interior gradient estimate yields $|Dv|\le C$ on $B_1$.
For large $R$, $|v|\ge1/2$ on $B_1$. Since $B_1$ is simply
connected, $v$ has a smooth argument $\varphi$ there, with
$|\nabla\varphi|\le 2|Dv|\le C$.

Starting from these bounds on $\nabla\varphi$ and
$\varepsilon^{-2}(1-|v|)$, the induction argument of
Bethuel--Brezis--Hélein \cite[Step~B.6]{BBH93}
tells us that 
\[
 \|\nabla\varphi\|_{C^1(B_{1/2})}
 +\varepsilon^{-2}\|1-|v|\|_{C^2(B_{1/2})}\le C .
\]
Scaling back at $y=0$, we obtain for a local argument $\vartheta$ of $u$
\begin{equation}\label{mass}
 |D^jz(x)|\le CR^{-2-j},\qquad |D^j\vartheta(x)|\le CR^{-j},
 \qquad j=1,2 .
\end{equation}

For $r=|w|$ we have $1-f(r)=z$. By \cite[Lemma~A.1(ii)]{GPS},
\[
 1-f(r)=\frac1{2r^2}+O(r^{-4}),\quad
 f'(r)=r^{-3}+O(r^{-5}),\quad
 f''(r)=O(r^{-4}),\quad f'''(r)=O(r^{-5}).
\]
Thus $r\sim R/|d|$. Differentiating $f(r)=1-z$ and using
\eqref{mass}, we obtain
\[
 Dr=-\frac{Dz}{f'(r)}=O(1),\qquad
 D^2r=-\frac{D^2z+f''(r)Dr\otimes Dr}{f'(r)}=O(R^{-1}).
\]
The conclusion follows from $w=r e^{i\vartheta}$ and \eqref{mass}.
\end{proof}

\section{The second variation and the stress tensor}\label{pull}

We will compute the sum in \eqref{rig} in a frame adapted to the
vortex $U$. The two translation fields solve the linearized
equation at $U$, so the chain rule leaves only terms involving
$Dw\,Dw^t-\Id$ and $\Delta w$. The equation for $w$ expresses
$\Delta w$ in terms of the same matrix. We then use the stress
tensor of $u$ to introduce a negative quadratic term without
changing the integral.

Where $r=|w|>0$, let $\vartheta$ be a local argument of $w$, so
that $w=re^{i\vartheta}$. In the frame $e=w/r$, $e_T=ie$, the
rows of $Dw$ are $(\nabla r)^t$ and $r(\nabla\vartheta)^t$.
The gradient $\nabla\vartheta$ is independent of the choice of
argument. With
\[
 A=|\nabla r|^2,\qquad B=r^2|\nabla\vartheta|^2,\qquad
 C=r\nabla r\cdot\nabla\vartheta ,
\]
we have
\[
 Dw\,Dw^t-\Id=\begin{pmatrix}A-1&C\\C&B-1\end{pmatrix},
 \qquad |Dw\,Dw^t-\Id|^2=(A-1)^2+(B-1)^2+2C^2 .
\]

The radial and tangential eigenvalues of $DU$ are $f'$ and $f/r$,
respectively. Primes denote derivatives with respect to $r$.
By \eqref{ode},
\begin{equation}\label{rules}
 (f/r)'=\frac{f'}r-\frac f{r^2},\qquad
 f''=-(f/r)'-(1-f^2)f .
\end{equation}
At a fixed point we choose orthonormal axes in both planes that
agree with $e,e_T$ there. Differentiating $U(z)=f(|z|)z/|z|$ in
these fixed axes, we obtain
\begin{align*}
 \partial_1 U&=f'e,& \partial_2 U&=(f/r)e_T,\\
 \partial_{11} U&=f''e,& \partial_{22} U&=(f/r)'e,& \partial_{12} U&=(f/r)'e_T,\\
 \partial_{111} U&=f'''e,& \partial_{122} U&=(f/r)''e,&
 \partial_{112} U&=(f/r)''e_T,& \partial_{222} U&=\tfrac3r(f/r)'e_T .
\end{align*}
Since $U$ and $U\circ w$ both solve \eqref{GL}, the chain rule implies
\[
 DU(w)\Delta w=-\sum_{i,j=1}^2 \partial_{ij} U(w)(Dw\,Dw^t-\Id)_{ij}.
\]
We use the subscripts $R$ and $T$ for components along $e$ and
$e_T$, respectively. Since $f'$ and $f/r$ are positive, we obtain
\begin{equation}\label{P}
 (\Delta w)_R=-\frac{f''(A-1)+(f/r)'(B-1)}{f'},\qquad
 (\Delta w)_T=-2\left(\frac{f'}f-\frac1r\right)C .
\end{equation}
By Lemma~\ref{far}, $\Delta w=O(r^{-1})$ and $A=O(1)$ at infinity.
Since $f''/f'=O(r^{-1})$ and $(f/r)'/f'\sim-r$, the first identity
implies $B-1=O(r^{-2})$.

We now compute the second variation along the two fields $\xi_i$.
Let $\mathcal L_u=-\Delta-(1-|u|^2)+2u\otimes u$. In this section and the
next, integrals without a domain are over $\R^2$.
The translation fields satisfy $\mathcal L_U\partial_i U=0$
\cite{PR}.
Writing $w^\alpha$ for the components of $w$ and summing over
$\alpha,\beta$ in fixed axes, we find
\[
 \mathcal L_u\xi_i
 =-\partial_{i\alpha\beta}U(w)(Dw\,Dw^t-\Id)_{\alpha\beta}
  -\partial_{i\alpha}U(w)\Delta w^\alpha .
\]
The sum below is invariant under constant orthogonal changes of
the pair of fields. Contracting in the frame used above, we obtain
\begin{equation}\label{orig}
 \begin{aligned}
 \sum_i\xi_i\cdot\mathcal L_u\xi_i
  &=-\left(f'f'''+\frac fr(f/r)''\right)(A-1)\\
  &\quad-\left(f'(f/r)''+\frac{3f}{r^2}(f/r)'\right)(B-1)\\
  &\quad-\left(f'f''+\frac fr(f/r)'\right)(\Delta w)_R .
 \end{aligned}
\end{equation}
The three coefficients are $O(r^{-4})$, $O(r^{-2})$ and $O(r^{-3})$,
respectively. Since $B-1=O(r^{-2})$
and $\Delta w=O(r^{-1})$, the sum is $O(r^{-4})$ at infinity. It is smooth
on the plane, hence integrable by Lemma~\ref{far}. Integration
by parts yields
\[
 Q_u(\chi_R\xi_i)
 =\int\chi_R^2\xi_i\cdot\mathcal L_u\xi_i\,dx+
   \int|\nabla\chi_R|^2|\xi_i|^2\,dx
\]
for each $i$. Since $\xi_i=O(r^{-1})$, the second integral is
$O(R^{-2})$. Summing first and applying dominated convergence to
\eqref{orig}, we conclude that $\cQ$ exists and
\[
 \cQ=\int\sum_{i=1}^2\xi_i\cdot\mathcal L_u\xi_i\,dx .
\]

To introduce a quadratic term in this integral, we use the stress
tensor of $u$. With $\partial_z=(\partial_1-i\partial_2)/2$ and
$\partial_{\bar z}=(\partial_1+i\partial_2)/2$, the Hopf differential
is
\[
 \mathcal H=|\partial_1u|^2-|\partial_2u|^2
        -2i\,\partial_1u\cdot\partial_2u .
\]
Since $\Delta u=-(1-|u|^2)u$, differentiation yields the stress
identity of Miot \cite[pp.~163--164, before (2-8)]{Miot} in our
normalization,
\[
 \partial_{\bar z}\mathcal H
 =\Delta u\cdot\partial_1u-i\,\Delta u\cdot\partial_2u
 =\tfrac12\partial_z(1-|u|^2)^2 .
\]
By the proof of Lemma~\ref{far}, $|Du|=O(|x|^{-1})$ and
$1-|u|^2=O(|x|^{-2})$ at infinity. Thus $\mathcal H$ and
$(1-|u|^2)^2$ belong to $L^2$. The Fourier symbols of $\partial_z$
and $\partial_{\bar z}$ have equal modulus and vanish only at the
origin. Therefore, Plancherel's theorem implies
$\int|\mathcal H|^2\,dx=\tfrac14\int(1-|u|^2)^4\,dx$.
Since $u=f(r)e^{i\vartheta}$, we have
\[
 Du^tDu=(f')^2\nabla r\otimes\nabla r
         +f^2\nabla\vartheta\otimes\nabla\vartheta .
\]
In terms of $A,B,C$ the integral identity becomes
\begin{equation}\label{Z}
 \int\left[\left((f')^2 A-\frac{f^2}{r^2} B\right)^2
        +\frac{4f^2(f')^2}{r^2}C^2-\frac{(1-f^2)^4}4\right]\,dx=0 .
\end{equation}

To cancel the constant term in this integrand at $A=B=1$, $C=0$,
we use the radial stress
\[
 T=\frac12\left((f')^2-\frac{f^2}{r^2}\right)-\frac{(1-f^2)^2}4 .
\]
By \eqref{rules}, $rT'=f^2/r^2-(f')^2$. Hence
\[
 (2rT^2)'+2T^2=-\left((f')^2-\frac{f^2}{r^2}\right)^2+\frac{(1-f^2)^4}4 .
\]
Since $\Delta r=(\Delta w)_R+B/r$, the left hand side is the value
at $A=B=1$ of
\[
 \Div(2rT^2\nabla r)=(2rT^2)'A+2T^2B+2rT^2(\Delta w)_R .
\]
The field $2rT^2\nabla r=2T^2Dw^t w$ extends smoothly across $w=0$ since
$T$ is smooth in $r^2$ near zero. At infinity the field is
$O(r^{-3})$, so its boundary integral on $\partial B_R$ is
$O(R^{-2})$ by Lemma~\ref{far}. Hence, we may  subtract both the
integrand in \eqref{Z} and $\Div(2rT^2\nabla r)$ from \eqref{orig} under
the integral. Substituting $(\Delta w)_R$ from \eqref{P}, we obtain
\begin{equation}\label{qstress}
 \begin{aligned}
 \cQ=\int\big[&F(A-1)+G(B-1)\\
              &-\left((f')^2(A-1)-\frac{f^2}{r^2}(B-1)\right)^2
               -\frac{4f^2(f')^2}{r^2}C^2\big]\,dx ,
 \end{aligned}
\end{equation}
where $F$ and $G$ are the coefficients of $A-1$ and $B-1$ in this
expansion. The two negative squares alone cannot yield
\eqref{rig}. They vanish whenever $C=0$ and
$(f')^2(A-1)=(f^2/r^2)(B-1)$, even if $A$ and $B$ differ from one.
We must also cancel the two linear terms, which can have either sign.

 \section{A weighted identity for the Hessian}\label{hess}

To prove \eqref{rig}, we add to $\cQ$ the integral of a nonnegative
expression involving the Hessian of $w$. We choose the weights in
this expression so that integration by parts cancels the linear
terms in \eqref{qstress}. We then estimate the remaining quadratic
form in $A-1,B-1,C$.

For a symmetric $2\times2$ matrix $M$, we denote its trace free
part by
\[
 \tf M=M-\tfrac12(\operatorname{tr}M)\Id .
\]
Equation \eqref{P} determines the trace $\Delta w$ of $D^2w$.
We shall use the trace free part of the Hessian. Since $w$ takes
values in $\R^2$, we apply $\tf$ to the Hessian of each component
of $w$. This defines $X=\tf D^2w$, a matrix with vector entries.
For $i,j\in\{1,2\}$, let $\delta_{ij}$ denote the Kronecker delta.
Then
\[
 X_{ij}=\partial_{ij}w-\tfrac12\delta_{ij}\Delta w .
\]
At a point where $r=|w|>0$, the vectors $e=w/r$ and $e_T=ie$
are normal and tangent to the circle of radius $r$ at $w(x)$.
The radial and tangential components of $X$ are the real
symmetric matrices $X_R$ and $X_T$ defined by
\[
 (X_R)_{ij}=e\cdot X_{ij},\qquad (X_T)_{ij}=e_T\cdot X_{ij}.
\]

We call the positive coefficients of $|X_R|^2$ and $|X_T|^2$
the \emph{radial weight} and the \emph{tangential weight},
respectively. We also include a mixed term involving $X_R$ and
$\tf(Dw^tDw)$. To cancel the linear terms in \eqref{qstress}, we
first prescribe the sum $H$ of the weights and a function $Y$
which determines the mixed term once the weights are fixed.
We take
\begin{equation}\label{weights}
 \begin{aligned}
 H&=\frac{(1-f^2)^2}2+2r^2T^2,\\
 Y&=\frac{H'}2-r\left[2T\left((f')^2+\frac{f^2}{r^2}\right)
              +\big((f/r)'\big)^2\right]-ff'(1-f^2).
 \end{aligned}
\end{equation}
After we subtract $\Div(2rT^2\nabla r)$ from \eqref{orig}, the
coefficient of $-(\Delta w)_R$ simplifies by \eqref{rules} and
$rT'=f^2/r^2-(f')^2$ to
\[
 f'f''+\frac fr(f/r)'+2rT^2
 =Y+ff'(1-f^2)+4rT(f')^2 .
\]
By \eqref{P}, the term $-Y(\Delta w)_R$ contributes
$f''Y/f'$ to $F$ and $(f/r)'Y/f'$ to $G$. Collecting terms, we obtain
\begin{equation}\label{lin}
 \begin{aligned}
 2F&=2\frac{f''}{f'}Y-Y'-\frac{H'-Y}r,\\
 2G&=2\frac{(f/r)'}{f'}Y-(H'-Y)'-\frac Yr .
 \end{aligned}
\end{equation}
For the remaining terms, \eqref{weights} and the formula for $T'$
imply
\[
 H'-Y=r\left[\big((f/r)'\big)^2+2T^2+4T\frac{f^2}{r^2}\right].
\]
Differentiating this expression and $Y$ in \eqref{weights}, we use
$(f/r)''=-3(f/r)'/r-(1-f^2)f/r$ and $f'''=-(f/r)''-(1-3f^2)f'$.
The last two terms in each line of \eqref{lin} then agree with
twice the corresponding coefficient in \eqref{qstress} after
removing the contribution of $-Y(\Delta w)_R$.

The identities \eqref{lin} leave the ratio of the weights free.
For the cancellation of the linear terms, we need only keep $H$
fixed and adjust the mixed term to preserve $Y$. To make the
remaining quadratic form negative definite, we take the tangential
weight to be $1+9r^2/20$ times the radial weight. The weights agree
at the origin, and the radial weight decays two powers of $r$ faster
at infinity. Both weights are positive since $f<1$ and $H>0$ by
\eqref{weights}.

Let $\mathcal G$ be the matrix with these weights as eigenvalues
in the directions $e$ and $e_T$, respectively. Its trace is $H$.
In the frame $(e,e_T)$ we have
\[
 \mathcal G=\frac H{40+9r^2}
 \begin{pmatrix}20&0\\0&20+9r^2\end{pmatrix}.
\]

Since $re=w$, the same matrix in fixed coordinates is
\[
 \mathcal G(w)=\frac H{40+9r^2}\big((20+9r^2)\Id-9w\otimes w\big).
\]
Let $\Div_w$ denote divergence in the plane of $w$, applied to
each row in these coordinates. The radial component
of the divergence of $\mathcal G$ is the derivative of the radial
weight plus the difference of the radial and tangential weights
divided by $r$. We define the coefficient of the mixed term by
\[
 \tau=e\cdot\Div_w\mathcal G-Y
     =\left(\frac{20H}{40+9r^2}\right)'-\frac{9rH}{40+9r^2}-Y .
\]
For real $2\times2$ matrices $M,N$, we use the scalar product
$M:N=\operatorname{tr}(M^tN)$. With this notation, the mixed term
is $\tau X_R:\tf(Dw^tDw)$. Completing the square in $X_R$, we
define the nonnegative expression
\begin{equation}\label{square}
 \cS=\frac{20H}{40+9r^2}
 \left|X_R+\frac{(40+9r^2)\tau}{40H}\tf(Dw^tDw)\right|^2
 +\frac{(20+9r^2)H}{40+9r^2}|X_T|^2 .
\end{equation}

\subsection{Integration by parts for the Hessian terms}

In fixed orthonormal coordinates let $w^\alpha$ be the components
of $w$ and set $X^\alpha=\tf D^2w^\alpha$ for $\alpha=1,2$.
Thus $X_{ij}=\big((X^1)_{ij},(X^2)_{ij}\big)$. For a matrix $M$
and vectors $v,z$, we use $M(v,z)=v\cdot Mz$.

For the entries $\mathcal G_{\alpha\beta}$ of $\mathcal G$ in these
coordinates we set $\mathcal G_{\alpha\beta,\gamma}
=\partial\mathcal G_{\alpha\beta}/\partial w^\gamma$. We evaluate these functions at
$w(x)$ and sum repeated Greek indices from $1$ to $2$. Integration
by parts yields
\begin{align}
 \int \mathcal G_{\alpha\beta}X^\alpha:X^\beta\,dx
 &=\int\tfrac12\mathcal G_{\alpha\beta}\Delta w^\alpha\Delta w^\beta\,dx
 \notag\\*
 &\quad+\int\mathcal G_{\alpha\beta,\gamma}
 \left[\tfrac12(\nabla w^\gamma\cdot\nabla w^\alpha)\Delta w^\beta
       -X^\beta(\nabla w^\gamma,\nabla w^\alpha)\right]\,dx .
 \label{boch}
\end{align}
To see this, take the divergence in the spatial index $j$ of
$\mathcal G_{\alpha\beta}
 (\partial_i w^\alpha\,\partial_{ij}w^\beta-
  \partial_j w^\alpha\,\Delta w^\beta)$, summing over $i$.
The third derivatives cancel. Substitution of
$D^2w^\beta=X^\beta+\tfrac12(\Delta w^\beta)\Id$ yields \eqref{boch}.

Along $e$ the frame is constant, so the radial derivative of
$\mathcal G$ is obtained by differentiating the diagonal entries.
Along $e_T$ the frame rotates at rate $1/r$. Using the formula for
$\tau$, we thus obtain the two matrices
\[
 \begin{pmatrix}\tau+Y&0\\0&H'-\tau-Y\end{pmatrix}
 +\frac{9rH}{40+9r^2}\begin{pmatrix}1&0\\0&-1\end{pmatrix},
 \qquad
 -\frac{9rH}{40+9r^2}\begin{pmatrix}0&1\\1&0\end{pmatrix}.
\]
Since $Dw^tDw=\nabla r\otimes\nabla r+
r^2\nabla\vartheta\otimes\nabla\vartheta$, we have
\begin{align*}
 |\tf(Dw^tDw)|^2&=\tfrac12(A-B)^2+2C^2,\\
 X_R:\tf(Dw^tDw)&=X_R(\nabla r,\nabla r)
                    +r^2X_R(\nabla\vartheta,\nabla\vartheta).
\end{align*}
Expanding \eqref{square} and using \eqref{boch}, we obtain
\begin{equation}\label{expanded}
 \begin{aligned}
 \int\cS\,dx
 &=\frac12\int\mathcal G\Delta w\cdot\Delta w\,dx
   +\int\frac{(40+9r^2)\tau^2}{160H}\big((A-B)^2+4C^2\big)\,dx\\
 &\quad+\frac12\int\left[(\tau+Y)A
               +\frac{9rH}{40+9r^2}(A-B)\right](\Delta w)_R\,dx\\
 &\quad+\frac12\int\left(H'-\tau-Y-\frac{18rH}{40+9r^2}\right)
                   C(\Delta w)_T\,dx\\
 &\quad-\int\left(Y+\frac{9rH}{40+9r^2}\right)X_R(\nabla r,\nabla r)\,dx\\
 &\quad+\int\left(\tau+\frac{9rH}{40+9r^2}\right)
                   r^2X_R(\nabla\vartheta,\nabla\vartheta)\,dx\\
 &\quad-\int\left(H'-\tau-Y-\frac{18rH}{40+9r^2}\right)
                   rX_T(\nabla r,\nabla\vartheta)\,dx .
 \end{aligned}
\end{equation}

To remove the last three terms, we differentiate $\nabla r$ and
$r\nabla\vartheta$ in fixed axes. We obtain
\begin{align*}
 \partial_{ij}r&=(X_R)_{ij}+\tfrac12\delta_{ij}(\Delta w)_R
            +r\,\partial_i\vartheta\,\partial_j\vartheta,\\
 \partial_i(r\partial_j\vartheta)&=(X_T)_{ij}
            +\tfrac12\delta_{ij}(\Delta w)_T-\partial_i\vartheta\,\partial_j r .
\end{align*}
For every smooth function $\phi$ of $r>0$, the product rule yields
\begin{align*}
 \Div(\phi A\nabla r)&=2\phi X_R(\nabla r,\nabla r)+\phi'A^2\\*
    &\quad+\phi\left(2A(\Delta w)_R+\frac{AB+2C^2}r\right),\\
 \Div(\phi B\nabla r)&=2\phi rX_T(\nabla r,\nabla\vartheta)+\phi'AB\\*
    &\quad+\phi\left(C(\Delta w)_T+B(\Delta w)_R+\frac{B^2-2C^2}r\right),\\
 \Div(\phi r C\nabla\vartheta)&=\phi\big[r^2X_R(\nabla\vartheta,\nabla\vartheta)
                     +rX_T(\nabla r,\nabla\vartheta)\big]+\phi'C^2\\*
    &\quad+\phi\left(\frac{B(\Delta w)_R+3C(\Delta w)_T}2
                    +\frac{B^2-AB-C^2}r\right).
\end{align*}
Consequently, the Hessian terms in \eqref{expanded} cancel when
we add the divergence of the vector field
\[
 \frac12\left[YA+(H'-Y)B+\frac{9rH}{40+9r^2}(A-B)\right]\nabla r
 -\left(\tau+\frac{9rH}{40+9r^2}\right)rC\nabla\vartheta .
\]
The last two identities contribute
$\big(H'-Y-\tau-18rH/(40+9r^2)\big)rX_T(\nabla r,\nabla\vartheta)$.

We justify these integrations even for a nonisolated zero set.
By the series of Hervé--Hervé \cite[(2) and Proposition~1]{HH},
$f/r$ and $f'$ are smooth functions of $r^2$ near zero. The same
holds for $H$, so the formula for $\mathcal G$ in fixed coordinates
shows that it extends smoothly across $w=0$. Each of $H'$, $Y$
and $\tau$ is $r$ times a smooth function of $r^2$. Moreover,
$\nabla r=Dw^t e$ and $r\nabla\vartheta=Dw^t e_T$. Thus the vector
field above extends by zero to a locally Lipschitz field. Indeed,
the factors involving $Dw$ are smooth in fixed coordinates, and
the homogeneous extension of degree one of each smooth angular
factor is Lipschitz.
The equation is elliptic with polynomial nonlinearity. Thus $u$ is
real analytic by \cite{Morrey}, and the zero set of $|u|^2$ has
measure zero by \cite{Mityagin}. Since the weak derivatives of the
extended fields agree almost everywhere with their classical
derivatives, the divergence identities hold in distributions.

At infinity the expansions of $f,f'$ in the proof of Lemma~\ref{far},
together with \eqref{rules} and \eqref{weights}, imply
\begin{align*}
 T&=-\tfrac12 r^{-2}+O(r^{-4}),& H&=\tfrac12r^{-2}+O(r^{-4}),\\
 H'&=-r^{-3}+O(r^{-5}),& Y&=-\tfrac12r^{-3}+O(r^{-5}).
\end{align*}
The radial weight is $(10/9)r^{-4}+O(r^{-6})$ and the tangential
weight is $O(r^{-2})$. In the formula for $\tau$ the terms of order
$r^{-3}$ cancel, so $\tau=O(r^{-5})$. In particular, for all
sufficiently large $r$,
\[
 \frac1{2r^4}\le\frac{20H}{40+9r^2}\le\frac2{r^4},\qquad
 \frac{(40+9r^2)\tau^2}{20H}|\tf(Dw^tDw)|^2=O(r^{-6}).
\]
By \eqref{rules}, $H'',Y',\tau'=O(r^{-4})$, and the first and
second derivatives of both weights are $O(r^{-3})$ and $O(r^{-4})$,
respectively. The field in the combined divergence is $O(r^{-3})$.
In particular the boundary term in \eqref{boch} is bounded by
\[
 O(R)\sup_{\partial B_R}\bigl(|\mathcal G(w)|\,|Dw|\,|D^2w|\bigr)
 =O(R^{-2}).
\]
The same bound holds for the boundary integrals of the field above
and of $H'\nabla r$, whose divergence we use below. Together with
$\Delta w,X=O(r^{-1})$ and $B-1=O(r^{-2})$, these estimates justify
the integrations on the whole plane.

\subsection{Cancellation of the linear terms}

We add \eqref{qstress}, \eqref{expanded} and the integral of the
divergence just computed. To cancel the constant term we subtract
from the integrand
\[
 \tfrac12\Div(H'\nabla r)
 =\tfrac12\big[H''A+H'\big(B/r+(\Delta w)_R\big)\big].
\]
By \eqref{P} the resulting integrand is a polynomial of degree at
most two in $A-1,B-1,C$ and is even in $C$. To see how the choice
of weights enters, we collect the linear terms contributed by
\eqref{expanded} and the two divergences. Their sum is
\[
 Y(\Delta w)_R
 +\frac12\left(Y'+\frac{H'-Y}r\right)(A-1)
 +\frac12\left((H'-Y)'+\frac Yr\right)(B-1).
\]
Only $H$ and $Y$ occur here. Substituting $(\Delta w)_R$ from
\eqref{P} and using \eqref{lin}, we obtain $-F(A-1)-G(B-1)$,
which cancels the linear part of \eqref{qstress}.

The remaining integrand is quadratic and even in $C$. Thus the
only monomials that can occur are
\[
 (A-1)^2,\qquad (A-1)(B-1),\qquad (B-1)^2,\qquad C^2 .
\]
We denote their coefficients, in this order, by
$\qa,\qb,\qc,\qe$. Each is a function of $r$ alone. We obtain
\begin{equation}\label{id}
 \cQ+\int\cS\,dx
 =\int\big[\qa(A-1)^2+\qb(A-1)(B-1)+\qc(B-1)^2+\qe C^2\big]\,dx .
\end{equation}
To compute the coefficients we use \eqref{lin} to eliminate $Y'$
and $H''$ outside $\tau'$. The identity $1/r-(f/r)'/f'=f/(r^2 f')$
simplifies $\qc$, and setting $A=B$ and $C=0$ determines
$\qa+\qb+\qc$. We obtain
\begin{equation}\label{coeff}
 \begin{aligned}
 \qa={}&-F-\frac12\left(\tau+Y+\frac{27rH}{40+9r^2}\right)
                  \left(\frac{f''}{f'}+\frac1r\right)
       +\frac{10H}{40+9r^2}\left(\frac{f''}{f'}\right)^2\\
       &\quad-\frac{\tau}{2r}+\frac{(40+9r^2)\tau^2}{160H}-(f')^4,\\
 \qc={}&\frac{f}{2r^2f'}\left(H'-\tau-Y-\frac{27rH}{40+9r^2}\right)
       +\frac{10H}{40+9r^2}\left(\frac{(f/r)'}{f'}\right)^2\\
       &\quad-\frac{\tau}{2r}+\frac{(40+9r^2)\tau^2}{160H}-\frac{f^4}{r^4},\\
 \qa+\qb+\qc={}&-F-G+\frac{10H}{40+9r^2}\left(\frac{f(1-f^2)}{f'}\right)^2
       +\frac{H'f(1-f^2)}{2f'}-\left((f')^2-\frac{f^2}{r^2}\right)^2,\\
 \qe={}&\frac{2(20+9r^2)H}{40+9r^2}\left(\frac{f'}f-\frac1r\right)^2
       +2\left(2\tau+Y-H'+\frac{27rH}{40+9r^2}\right)
           \left(\frac{f'}f-\frac1r\right)\\
       &\quad-\left(\frac{18rH}{40+9r^2}\right)'
       -\frac{\tau}r-\tau'+\frac{(40+9r^2)\tau^2}{40H}
       -\frac{4f^2(f')^2}{r^2} .
 \end{aligned}
\end{equation}

The quadratic coefficients in \eqref{coeff} depend on the ratio
of the weights. The following estimate explains the choice
$1+9r^2/20$ in \eqref{square}. For symmetric matrices, $M<N$
means that $N-M$ is positive definite.
\begin{lemma}\label{sign}
The functions in \eqref{coeff} extend continuously to $r=0$.
For every $r\ge0$,
\begin{equation}\label{ineq}
 \begin{pmatrix}\qa&\qb/2\\ \qb/2&\qc\end{pmatrix}
 <-\frac1{1000}\begin{pmatrix}(1+r^2)^{-3}&0\\0&(1+r^2)^{-1}\end{pmatrix},
 \qquad \qe<-\frac{2}{1000(1+r^2)^3}.
\end{equation}
\end{lemma}
The proof of this lemma will be postponed to next section.

\begin{proof}[Proof of Proposition~\ref{stronger} assuming Lemma~\ref{sign}]
We apply the matrix inequality in \eqref{ineq} to $(A-1,B-1)$.
By the bound on $\qe$ and $\cS\ge0$, identity \eqref{id} implies
\begin{align*}
 \cQ&\le-\frac1{1000}\int\left(\frac{(A-1)^2+2C^2}{(1+r^2)^3}
                         +\frac{(B-1)^2}{1+r^2}\right)\,dx\\
    &\le-\frac1{1000}\int\frac{|Dw\,Dw^t-\Id|^2}{(1+r^2)^3}\,dx .
\end{align*}
This is \eqref{rig} and the proof is thus completed.
\end{proof}

 \section{Negative definiteness of the quadratic form}\label{verify}

Completing the square in \eqref{id} reduces Lemma~\ref{sign} to
four scalar inequalities. We use \eqref{ode} to bound $f$ and its
logarithmic derivative on the whole half line. The four inequalities
then follow from the signs of polynomial coefficients.

\begin{proof}[Proof of Lemma~\ref{sign}]
Let $s=r^2$ and $k=s+3$. The two weights in \eqref{ineq} differ
by a factor of $(1+s)^2$, so we scale the second variable by $k$.
For $\xi,\eta\in\R$ we have
\[
\begin{aligned}
 -k^3(\qa\xi^2+\qb\xi\eta+\qc\eta^2)
 ={}&-\frac{k^2\qb}{4}(2\xi+k\eta)^2\\
 &+k^2(\qb-k\qa)\xi^2
 +k\left(\frac{k\qb}{4}-\qc\right)(k\eta)^2 .
\end{aligned}
\]
It suffices to prove the four inequalities
\begin{equation}\label{four}
\begin{aligned}
 -\frac{k^2\qb}{4}&>\frac1{100},&
 k^2(\qb-k\qa)&>\frac1{36},\\
 k\left(\frac{k\qb}{4}-\qc\right)&>\frac1{100},&
 -\frac{k^3\qe}{2}&>\frac1{36}.
\end{aligned}
\end{equation}
Indeed, dropping the first square and dividing by $k^3$ yields
the lower bound $\xi^2/(36k^3)+\eta^2/(100k)$ for the negative
of the quadratic form. Since $k\le3(1+s)$ and $36\cdot3^3<1000$,
this bound and the last inequality in \eqref{four} imply \eqref{ineq}.

We seek bounds $p(1-E)\le f\le p(1+E)$ with
\[
 p(r)=r\sqrt{\frac{P(s)}{Q(s)}},\qquad E(r)=\frac1{(s+16)^3}.
\]
With $t=s/29$, we choose
\[
\begin{aligned}
 P(s)&=20+87t+147t^2+110t^3+87t^4,\\
 Q(s)&=(1+s)P(s)+\tfrac15(194+76t+70t^2+45t^3).
\end{aligned}
\]
To check the two bounds, let
\[
 \mathcal N y=y''+\frac{y'}r-\frac y{r^2}+(1-y^2)y,\qquad
 R=\frac{\mathcal N p}{p}.
\]
Primes denote derivatives with respect to $r$ and subscripts $s$
denote derivatives with respect to $s$. Setting
$\lambda=rp'/p=1+s(P_s/P-Q_s/Q)$, we obtain
\[
 R=2\lambda_s+\frac{\lambda^2-1}{s}+1-\frac{sP}{Q}.
\]
For $\sigma=\pm1$ let $y_\sigma=p(1+\sigma E)$. Differentiating
the product and using the formula for $E$, we find
\[
 \frac{\sigma\mathcal N y_\sigma}{pE}
 =\sigma(1+\sigma E)\frac R E
 +\frac{12\bigl(3s-16-(s+16)\lambda\bigr)}{(s+16)^2}
 -p^2(1+\sigma E)(2+\sigma E).
\]
To check the signs for both choices of $\sigma$, we expand the
polynomials
\[
 (PQ)^{24}\left(3+2\sigma\frac R E\right),\qquad
 -(PQ)^{24}(s+16)^6\frac{\sigma\mathcal N y_\sigma}{pE}.
\]
All their coefficients are positive. The polynomials
$PQ\lambda$, $Q-sP$ and $(s+4)P-Q$ have nonnegative coefficients
and positive constant terms. Thus for $r>0$,
\[
 \mathcal N y_- >0>\mathcal N y_+,\qquad
 |R|\le\tfrac32 E,\qquad p'>0,\qquad \frac{s}{s+4}\le p^2<1.
\]

To deduce $y_-\le f\le y_+$, we use the identity
\[
 \big(rf^2(y/f)'\big)'=rf\big[\mathcal N y+y(y^2-f^2)\big],
\]
which follows from \eqref{ode}. On each component of $\{y_-/f>1\}$
the right hand side is positive for $y=y_-$. At the left end,
$rf^2(y_-/f)'$ is nonnegative. It vanishes at zero since both
functions vanish linearly. Thus $y_-/f$ would increase strictly,
although its limit at the right end, finite or infinite, is one.
This proves the lower bound. Reversing the inequalities on
$\{y_+/f<1\}$ proves the upper bound.

For $\omega=f/p$, equation \eqref{ode} yields
\[
 (rp^2\omega')'=rp^2\omega\big[p^2(\omega^2-1)-R\big].
\]
Since $|\omega-1|\le E\le1/4096$, $p^2<1$ and $|R|\le3E/2$,
we have
\[
 |(rp^2\omega')'|
 \le (1+E)(2+E+3/2)\,rp^2E
 \le 3.51\,rp^2E .
\]
The quantity $rp^2\omega'$ vanishes at zero and has a finite limit
at infinity. A nonzero limit would imply logarithmic growth of
$|\omega|$ since $p\to1$, contradicting $\omega\to1$.

For $s\le8$ we integrate from zero to $r$ and use the monotonicity
of $p$. For $s\ge8$ we integrate from $r$ to infinity, using $p^2<1$
in the integral and $p(r)^2\ge s/(s+4)$ at $r$. Evaluating the
integrals of $rE$ yields
\[
 \frac{|\omega'|}{rE}\le 3.51
 \begin{cases}
  (s+16)(s+32)/1024,&s\le8,\\
  (s+16)(s+4)/(4s^2),&s\ge8.
 \end{cases}
\]
Both expressions in the braces are bounded by $9/8$ on their
respective intervals. Since $3.51\cdot9/8<4(1-1/4096)$, we obtain
$|\omega'/(r\omega)|<4E$. Together with $|\omega^2-1|<3E$, this
allows us to express the two quantities needed in \eqref{coeff} as
\begin{equation}\label{enclose}
 M:=\frac{f^2}{r^2}=\frac P Q(1+3E\alpha),\qquad
 V:=\frac{rf'/f-1}{s}=\frac{P_s}P-\frac{Q_s}Q+4E\beta
\end{equation}
for some $\alpha,\beta\in(-1,1)$ depending on $s$.
By \eqref{ode}, the expansion of $f$ at zero is
$f(r)=f'(0)r(1-r^2/8+O(r^4))$. Thus \eqref{enclose} extends to
$s=0$ with $M(0)=f'(0)^2$ and $V(0)=-1/4$.

It remains to verify \eqref{four}. By \eqref{ode}, differentiation
along the solution in the variables $s,M,V$ takes the form
\[
 r\frac{d}{dr}=2s\partial_s+2sMV\partial_M
       -(4V+sV^2+1-sM)\partial_V .
\]
In particular,
\[
 \frac{f''}{rf'}=-\frac{V+1-sM}{1+sV},\qquad
 \frac{(f/r)'}{rf'}=\frac V{1+sV}.
\]
For each inequality in \eqref{four} of the form $\Phi>1/m$, we multiply
$m\Phi-1$ by $1280H(40+9s)^3$ and, for the first three inequalities,
also by $(1+sV)^2$. These factors are positive since $H>0$ and
$1+sV=rf'/f>0$ for $r>0$, while $H(0)=1/2$ and $1+sV=1$ at zero.
Substitution from \eqref{weights}, \eqref{lin} and \eqref{coeff}
provides four polynomials in $s,M,V$ of total degree at most $14$ in $M,V$.

Finally, to cover the full range of $\alpha$ and $\beta$ in
\eqref{enclose}, we set $\alpha=(x-1)/(x+1)$ and
$\beta=(y-1)/(y+1)$ with $x,y>0$. We multiply both $P$ and $Q$
by $5\cdot29^4$ to obtain integer coefficients without changing
$p$. After substitution of \eqref{enclose}, we multiply each
expression by the positive factor
\[
 \big[(s+16)^3PQ(1+x)(1+y)\big]^{14}.
\]
We used SymPy \cite{SymPy} to simplify the rational expressions
and expanded the resulting polynomials over the integers. In the
order of \eqref{four}, their degrees in $s$ are $168,168,168,170$.
For each polynomial of degree $n$ in $s$, the coefficient of
$s^i x^j y^\ell$ is positive for every $0\le i\le n$ and
$0\le j,\ell\le14$. This proves \eqref{four} for all $s\ge0$.
\end{proof}

\section*{Acknowledgements}
Yong Liu was supported by the National Natural Science Foundation of
China under Grant No.~12471204. Leiga Zhao was supported by the National Natural Science Foundation of
China under Grant No.~12571112.

The authors used  ChatGPT 6.2 during the exploration of the proof. AI output was not treated as mathematical authority. The authors independently worked and verified all theorem statements and  proofs and take full responsibility for the contents of the paper.


\begin{thebibliography}{99}
\small
\setlength{\itemsep}{3pt plus 1pt minus 1pt}
\bibitem{BBH93}
F. Bethuel, H. Brezis, and F. Hélein,
Asymptotics for the minimization of a Ginzburg--Landau functional,
\emph{Calc. Var. Partial Differential Equations} \textbf{1} (1993), 123--148.

\bibitem{BBH}
F. Bethuel, H. Brezis, and F. Hélein,
\emph{Ginzburg--Landau Vortices}, Progress in Nonlinear Differential
Equations and Their Applications \textbf{13}, Birkhäuser, Boston, 1994.
 

\bibitem{BrSym}
H. Brezis, Symmetry in nonlinear PDE's,
in \emph{Differential Equations: La Pietra 1996},
Proc. Sympos. Pure Math. \textbf{65}, Amer. Math. Soc.,
Providence, RI, 1999, 1--12.

\bibitem{Brezis}
H. Brezis, Some of my favorite open problems,
\emph{Rend. Lincei Mat. Appl.} \textbf{34} (2023), 307--335.

\bibitem{BMR}
H. Brezis, F. Merle, and T. Rivière,
Quantization effects for $-\Delta u=u(1-|u|^2)$ in $\R^2$,
\emph{Arch. Rational Mech. Anal.} \textbf{126} (1994), 35--58.

\bibitem{CET}
X. Chen, C. M. Elliott, and Q. Tang,
Shooting method for vortex solutions of a complex-valued Ginzburg--Landau equation,
\emph{Proc. Roy. Soc. Edinburgh Sect. A} \textbf{124} (1994), 1075--1088.

\bibitem{CLWY}
H.-G. Chen, Y. Liu, J. Wei, and W. Yang,
On Brezis' open problem 2.2,
\href{https://arxiv.org/abs/2608.15957}{arXiv:2608.15957} (2026).

\bibitem{CLWY2}
H.-G. Chen, Y. Liu, J. Wei, and W. Yang,
On Brezis' open problem 2.4,
\href{https://arxiv.org/abs/2610.34979}{arXiv:2610.34979} (2026).

\bibitem{CWYY}
H. Chen, J. Wei, H. Yan, and W. Yang,
Finite potential energy for entire solutions of the planar Ginzburg--Landau equation,
\href{https://arxiv.org/abs/2607.17490}{arXiv:2607.17490} (2026).

\bibitem{DFK}
M. del Pino, P. Felmer, and M. Kowalczyk,
Minimality and nondegeneracy of degree-one Ginzburg--Landau vortex as a Hardy's type inequality,
\emph{Int. Math. Res. Not.} (2004), no.~30, 1511--1527.

\bibitem{DJM}
M. del Pino, R. Juneman, and M. Musso,
Solvability for the Ginzburg--Landau equation linearized at the degree-one vortex,
\emph{J. Funct. Anal.} \textbf{289} (2025), 111105.

\bibitem{DKM}
M. del Pino, M. Kowalczyk, and M. Musso,
Variational reduction for Ginzburg--Landau vortices,
\emph{J. Funct. Anal.} \textbf{239} (2006), 497--541.

\bibitem{DLMWY}
M. del Pino, Y. Liu, M. Musso, J. Wei, and W. Yang,
Nondegeneracy and Morse index of Ginzburg--Landau vortices,
\href{https://arxiv.org/abs/2608.04976}{arXiv:2608.04976} (2026).

\bibitem{Esp}
P. Esposito, Some remarks concerning symmetry-breaking for the Ginzburg--Landau equation,
\emph{J. Funct. Anal.} \textbf{265} (2013), 2189--2203.

\bibitem{FJM}
G. Friesecke, R. D. James, and S. Müller,
A theorem on geometric rigidity and the derivation of nonlinear plate theory from three-dimensional elasticity,
\emph{Comm. Pure Appl. Math.} \textbf{55} (2002), 1461--1506.

\bibitem{GT}
D. Gilbarg and N. S. Trudinger,
\emph{Elliptic Partial Differential Equations of Second Order},
2nd ed., Classics in Mathematics, Springer, Berlin, 2001.

\bibitem{GPS}
P. Gravejat, E. Pacherie, and D. Smets,
On the stability of the Ginzburg--Landau vortex,
\emph{Proc. Lond. Math. Soc.} (3) \textbf{125} (2022), 1015--1065.

\bibitem{HH}
R.-M. Hervé and M. Hervé,
Étude qualitative des solutions réelles d'une équation différentielle liée à l'équation de Ginzburg--Landau,
\emph{Ann. Inst. H. Poincaré Anal. Non Linéaire} \textbf{11} (1994), 427--440.

\bibitem{INlocal}
R. Ignat and L. Nguyen,
Local minimality of $\R^N$-valued and $\mathbb S^N$-valued Ginzburg--Landau vortex solutions in the unit ball $B^N$,
\emph{Ann. Inst. H. Poincaré Anal. Non Linéaire} \textbf{41} (2024), 663--724.

\bibitem{INglobal}
R. Ignat and L. Nguyen,
Global minimality of the degree-one Ginzburg--Landau vortex solution in the unit ball in dimensions $n\ge2$,
\href{https://arxiv.org/abs/2609.35398}{arXiv:2609.35398} (2026).

\bibitem{Jerrard}
R. L. Jerrard, Lower bounds for generalized Ginzburg--Landau functionals,
\emph{SIAM J. Math. Anal.} \textbf{30} (1999), 721--746.

\bibitem{JS}
R. L. Jerrard and H. M. Soner, The Jacobian and the Ginzburg--Landau energy,
\emph{Calc. Var. Partial Differential Equations} \textbf{14} (2002), 151--191.

\bibitem{Kurzke}
M. Kurzke, The correlation coefficient for vortices in the plane,
\emph{J. Math. Anal. Appl.} \textbf{479} (2019), 333--336.

\bibitem{LL}
E. H. Lieb and M. Loss, Symmetry of the Ginzburg--Landau minimizer in a disc,
\emph{Math. Res. Lett.} \textbf{1} (1994), 701--715.

\bibitem{Lin}
F.-H. Lin, Solutions of Ginzburg--Landau equations and critical points of the renormalized energy,
\emph{Ann. Inst. H. Poincaré Anal. Non Linéaire} \textbf{12} (1995), 599--622.

\bibitem{LinLin}
F.-H. Lin and T.-C. Lin, Minimax solutions of the Ginzburg--Landau equations,
\emph{Selecta Math.} (N.S.) \textbf{3} (1997), 99--113.

\bibitem{LY}
X. Lin, D. Yang, S. Yang, W. Yuan, and Y. Zhang,
A solution of Problem 2.5 by Brezis on the planar Ginzburg--Landau equation,
\href{https://arxiv.org/abs/2609.19020}{arXiv:2609.19020} (2026).
 

\bibitem{SymPy}
A. Meurer et al., SymPy: symbolic computing in Python,
\emph{PeerJ Comput. Sci.} \textbf{3} (2017), e103.

\bibitem{Miot}
E. Miot, Dynamics of vortices for the complex Ginzburg--Landau equation,
\emph{Anal. PDE} \textbf{2} (2009), 159--186.

\bibitem{M95}
P. Mironescu, On the stability of radial solutions of the Ginzburg--Landau equation,
\emph{J. Funct. Anal.} \textbf{130} (1995), 334--344.

\bibitem{M96}
P. Mironescu, Les minimiseurs locaux pour l'équation de Ginzburg--Landau sont à symétrie radiale,
\emph{C. R. Acad. Sci. Paris Sér. I Math.} \textbf{323} (1996), 593--598.

\bibitem{Mityagin}
B. S. Mityagin, The zero set of a real analytic function,
\emph{Math. Notes} \textbf{107} (2020), 529--530.

\bibitem{Morrey}
C. B. Morrey, Jr., On the analyticity of the solutions of analytic non-linear elliptic systems of partial differential equations. Part I. Analyticity in the interior,
\emph{Amer. J. Math.} \textbf{80} (1958), 198--218.

\bibitem{OS1}
Yu. N. Ovchinnikov and I. M. Sigal, Ginzburg--Landau equation I. Static vortices,
in \emph{Partial Differential Equations and Their Applications},
CRM Proc. Lecture Notes \textbf{12}, Amer. Math. Soc., Providence, RI, 1997, 199--220.

\bibitem{OS2}
Yu. N. Ovchinnikov and I. M. Sigal, The energy of Ginzburg--Landau vortices,
\emph{European J. Appl. Math.} \textbf{13} (2002), 153--178.

\bibitem{OS3}
Yu. N. Ovchinnikov and I. M. Sigal, Symmetry-breaking solutions of the Ginzburg--Landau equation,
\emph{J. Exp. Theor. Phys.} \textbf{99} (2004), 1090--1107.

\bibitem{PR}
F. Pacard and T. Rivière,
\emph{Linear and Nonlinear Aspects of Vortices: The Ginzburg--Landau Model},
Progress in Nonlinear Differential Equations and Their Applications \textbf{39},
Birkhäuser, Boston, 2000.
 

\bibitem{Rodiac}
R. Rodiac, Stability conditions for mean-field limiting vorticities of the Ginzburg--Landau equations in 2D,
\emph{Canad. J. Math.} \textbf{77} (2025), 2029--2060.

\bibitem{SandMin}
E. Sandier, Locally minimising solutions of $-\Delta u=u(1-|u|^2)$ in $\R^2$,
\emph{Proc. Roy. Soc. Edinburgh Sect. A} \textbf{128} (1998), 349--358.

\bibitem{Sand}
E. Sandier, Lower bounds for the energy of unit vector fields and applications,
\emph{J. Funct. Anal.} \textbf{152} (1998), 379--403.
Erratum, \emph{J. Funct. Anal.} \textbf{171} (2000), 233.

\bibitem{SS1}
E. Sandier and S. Serfaty, Limiting vorticities for the Ginzburg--Landau equations,
\emph{Duke Math. J.} \textbf{117} (2003), 403--446.

\bibitem{SS2}
E. Sandier and S. Serfaty, Improved lower bounds for Ginzburg--Landau energies via mass displacement,
\emph{Anal. PDE} \textbf{4} (2011), 757--795.

\bibitem{Shafrir}
I. Shafrir, Remarks on solutions of $-\Delta u=(1-|u|^2)u$ in $\R^2$,
\emph{C. R. Acad. Sci. Paris Sér. I Math.} \textbf{318} (1994), 327--331.

\bibitem{Smy}
P. Smyrnelis, Gradient estimates for semilinear elliptic systems and other related results,
\emph{Proc. Roy. Soc. Edinburgh Sect. A} \textbf{145} (2015), 1313--1330.
 

\end{thebibliography}
\end{document}